\documentclass[11pt,reqno]{amsart}

\usepackage{tikz}
\usetikzlibrary{calc}
\usepackage[T1]{fontenc}
\usepackage{lmodern}
\usepackage[a4paper,margin=28mm]{geometry}
\usepackage{amsmath,amssymb,amsthm,mathtools}
\usepackage[expansion=false]{microtype}
\usepackage[colorlinks=true,linkcolor=blue!50!black,
citecolor=blue!50!black,urlcolor=blue!50!black]{hyperref}
\usepackage{xcolor}
\usepackage{subfig}
\usepackage{caption}
\usepackage{graphicx}
\usepackage{enumitem}
\usepackage{hyperref}
\usepackage[nameinlink,noabbrev]{cleveref}
\hypersetup{
	colorlinks=true,
	linkcolor=blue!55!black,
	citecolor=green!40!black,
	urlcolor=blue!60!black,
	pdftitle={Chain condition and heat kernel estimates on homogeneous p.c.f. self-similar sets},
	pdfauthor={Jin Gao and Zhenyu Yu}
}

\newtheorem{theorem}{Theorem}[section]
\newtheorem{proposition}[theorem]{Proposition}
\newtheorem{lemma}[theorem]{Lemma}
\newtheorem{corollary}[theorem]{Corollary}
\theoremstyle{definition}
\newtheorem{definition}[theorem]{Definition}
\theoremstyle{remark}
\newtheorem{remark}[theorem]{Remark}

\newcommand{\E}{\mathcal E}
\newcommand{\F}{\mathcal F}

\newcommand{\doi}[1]{\href{https://doi.org/#1}{\nolinkurl{doi:#1}}}

\newenvironment{acknowledgement}{\smallskip{\sc Acknowledgement.}\rm}{\smallskip}

\numberwithin{equation}{section}
\allowdisplaybreaks[2]
\AtEndDocument{
	\bigskip{\footnotesize%
		\textsc{School of Mathematics, Nanjing University, Nanjing 210093, China.}
		\par
		\textsc{School of Mathematics, Hangzhou Normal University, Hangzhou 310036, China}  \par
		\textit{E-mail address}: \texttt{gaojin@hznu.edu.cn} \par
	}
	\bigskip{\footnotesize
		\textsc{College of Science, National University of Defense Technology, Changsha 410073, China}  \par
		\textit{E-mail address}: \texttt{yuzy23@nudt.edu.cn} \par
	}
}

\title[chain condition and heat kernel estimates]
{Chain condition and heat kernel estimates on homogeneous p.c.f. self-similar sets}
\author{Jin Gao and Zhenyu Yu }
\date{}

\begin{document}
\begin{abstract}
We establish resistance and heat kernel estimates for a class of homogeneous post-critically finite (p.c.f.) self-similar sets, including non-nested fractals. We also prove that the chain condition is equivalent to quasiconvexity and to rectifiable connectivity of the boundary vertex set, and provide a simple criterion for the chain condition on p.c.f. self-similar sets. As an application, we consider the 21-map Vicsek cross as a non-nested example and derive full two-sided heat kernel estimates.
\end{abstract}


\maketitle
\enlargethispage{3pt}

\section{Introduction}

\begin{figure}[ht]
	\centering
	\begin{minipage}[t]{0.45\textwidth}
		\centering
		\includegraphics[width=\textwidth]{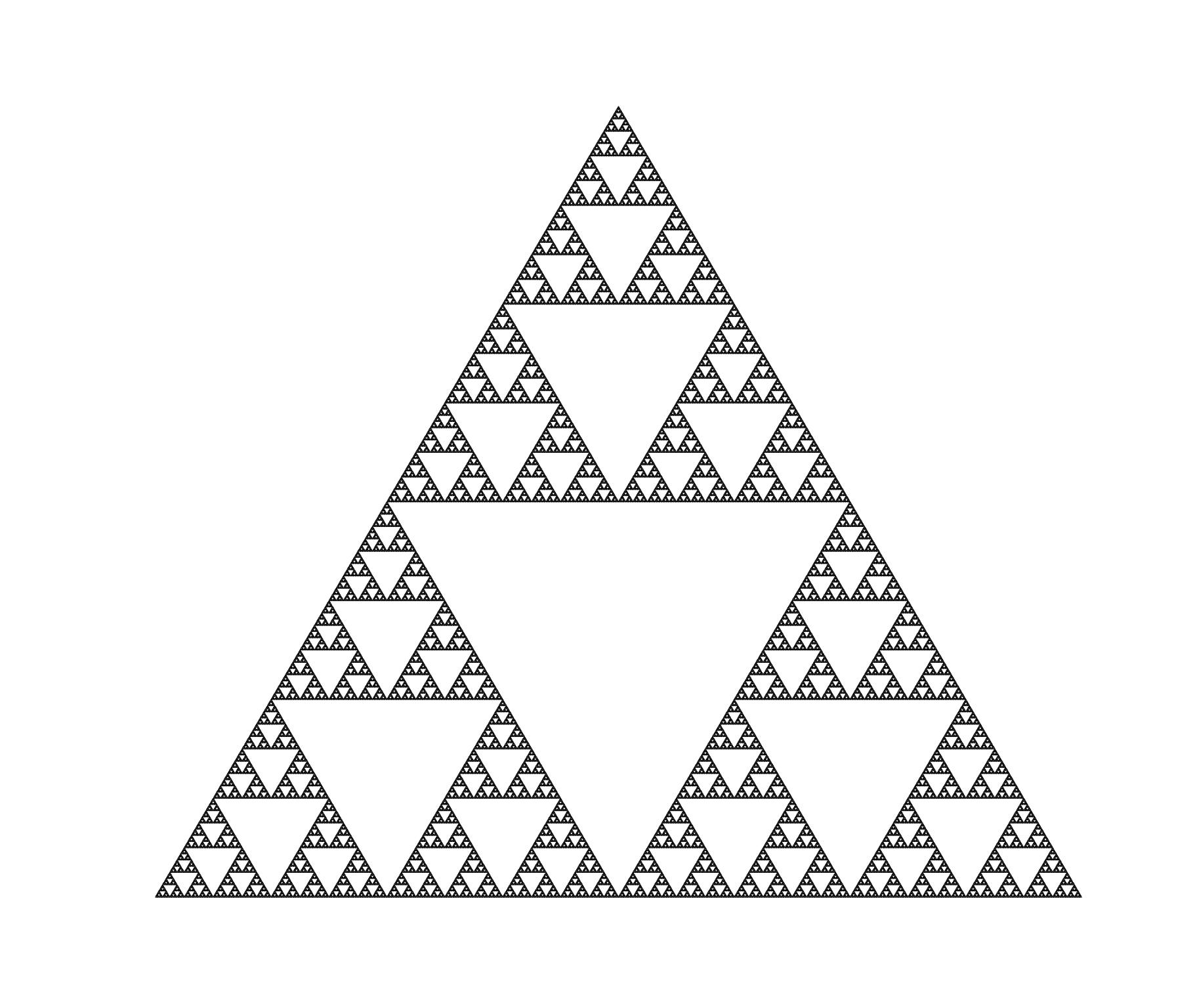}
		\caption{The Sierpi\'nski gasket}\label{fig_SG}
	\end{minipage}
	\begin{minipage}[t]{0.43\textwidth}
		\centering
		\includegraphics[width=\textwidth]{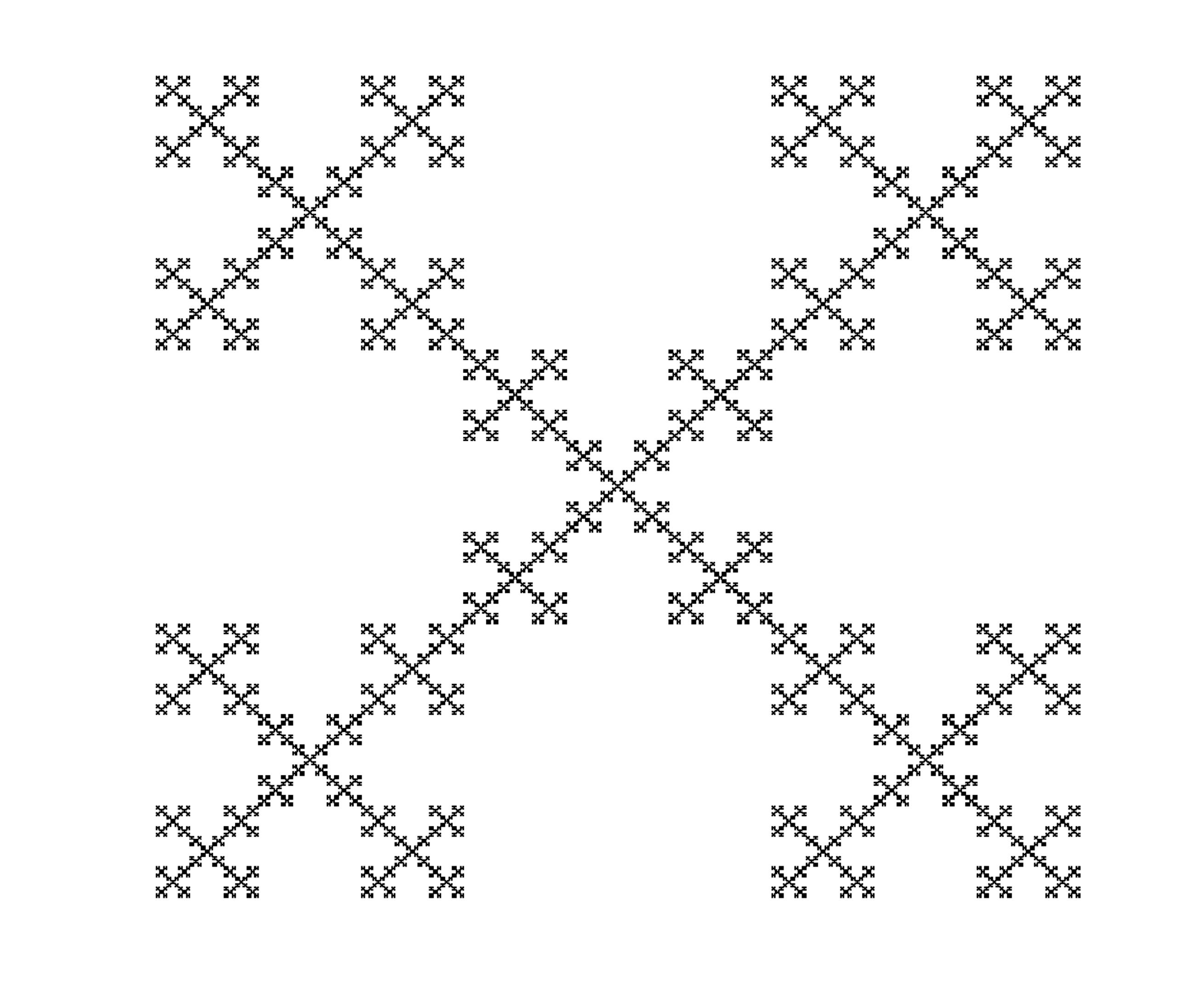}
		\caption{The Vicsek set}\label{fig_VC}
	\end{minipage}
\end{figure}

Heat kernel estimates are important to the study of analysis on metric measure spaces, serving as a bridge between analytic inequalities and geometric properties. While the classical Gaussian bounds are well understood on Riemannian manifolds, their analogues on fractals exhibit striking differences and require a more general framework. Indeed, fractals provide new examples whose phenomena are markedly different from those on Riemannian manifolds. On a complete non-compact Riemannian manifold, Grigor'yan \cite{Gri92} and Saloff-Coste \cite{Sal92} independently established that the following two-sided Gaussian estimate for the heat kernel
\begin{equation*}
	\frac{C_1}{V(x,\sqrt{t})}\exp\left(-C_2\frac{d(x,y)^2}{t}\right)\le p_t(x,y)\le\frac{C_3}{V(x,\sqrt{t})}\exp\left(-C_4\frac{d(x,y)^2}{t}\right)
\end{equation*}
is equivalent to the conjunction of the volume doubling property and the scale-invariant $L^2$-Poincar\'{e} inequality on balls. In contrast, on fractals, the appropriate heat kernel bound is the following two-sided \emph{sub-Gaussian} estimate
\begin{equation*}
	\frac{C_1}{V(x,t^{1/\beta})}\exp\left(-C_2\left(\frac{d(x,y)}{t^{1/\beta}}\right)^{\frac{\beta}{\beta-1}}\right)\le p_t(x,y)\le\frac{C_3}{V(x,t^{1/\beta})}\exp\left(-C_4\left(\frac{d(x,y)}{t^{1/\beta}}\right)^{\frac{\beta}{\beta-1}}\right),
\end{equation*}
where the parameter $\beta$, known as the \emph{walk dimension}, typically satisfies $\beta>2$ on fractals. Notice that when $\beta=2$,  the sub-Gaussian estimate reduces precisely to the Gaussian estimate. For instance, on the Sierpi\'nski gasket (see Figure \ref{fig_SG}), we have $\beta=\log 5/\log 2$ , and on the Vicsek set  (see Figure \ref{fig_VC}), $\beta=\log 15/\log 3$; see \cite{BP88,Kig89} and the references therein.

Hambly and Kumagai used the effective resistance metric and chemical exponent to establish heat kernel estimates on p.c.f. self-similar fractals in \cite{HK99}, showing that full two-sided bounds generally fail without symmetry.
The assumptions in \cite[Corollaries 4.20 and 4.22]{GYZ26} require justification: apart from trivial nested fractals, the existence of such heat kernel estimates is not automatic. In \cite{GYZ26}, an example based on \cite[Section 4]{HamblyKumagai.2004.PSPM} was used to show that these corollaries are meaningful for some non-nested fractals. Motivated by this, we provide further examples and study the chain condition systematically.

In this paper, we first prove that heat kernel estimates hold on a class of homogeneous p.c.f. self-similar sets. In \cite{GL20A}, Gu and Lau constructed the local regular Dirichlet form on such sets (see also \cite{GL20B,GYZ23}). Based on this construction, we derive the Morrey-Sobolev inequality and resistance estimates. By virtue of the equivalence between resistance estimates and heat kernel estimates established for metric spaces in \cite{BB04,Yan3,Eir26} (also see   \cite{BCK05,Hu08,Kum04}), we obtain two-sided heat kernel estimates on these sets. Very recently, Chen proved heat kernel estimates on the unbounded Sierpi\'nski carpet and the unbounded Sierpi\'nski gasket by using Gromov-Hausdorff convergence in \cite{Che26}. However, in order to obtain full two-sided heat kernel estimates, we still need to verify the chain condition (see \cite[Section 6]{GT12}). Gu, Lau, Qiu, and Ruan \cite{GLQR23} verified the chain condition to obtain a lower estimate for the sub-Gaussian heat kernel on nested fractals. To the best of our knowledge, very few works have directly verified the chain condition on non-nested p.c.f. fractals.

In addition, we provide two explicit examples in Section~\ref{sec:examples}, including the 21-map Vicsek cross and the 15-map Sierpi\'nski sickle, introduced in \cite{GL20A,GL20B}. The 21-map Vicsek cross is quasiconvex and provides a non-nested example for which the chain condition holds; consequently, we obtain full two-sided heat kernel estimates.  For the 15-map Sierpi\'nski sickle, resistance estimates hold but the chain condition fails. Hence resistance estimates alone do not yield a full off-diagonal lower bound in the Euclidean metric. %only sub-Gaussian upper bounds and near-diagonal lower bounds can be obtained.

\textbf{Notation}: The letters $C$, $C_{i}$, $c$, $c_i$
are universal positive constants depending only on $K$, which may vary at
each occurrence. The sign $\asymp$ means that the ratio of the two sides is bounded from above and below by positive constants.

\section{Preliminaries and the main result}\label{sec:setup}
In this section, we recall the Dirichlet form and effective resistance on p.c.f. self-similar sets and state the main result.
\subsection{Homogeneous p.c.f. self-similar sets}

We will work with connected \emph{homogeneous p.c.f. self-similar sets} in $%
\mathbb{R}^d$ that are the attractors of p.c.f.
IFSs $\left\{F_{i}\right\}_{i=1}^{N}$, where `\emph{homogeneous}' means that
the mappings are of the form
\begin{equation}
	F_{i}(x)=\rho\left(x-b_{i}\right)+b_{i}, \quad 1 \leq i \leq N,  \label{f_i}
\end{equation}
where $\rho\in(0,1)$ is the contraction ratio and $b_i\in \mathbb{R}^d$.
To recall the definition of a p.c.f. IFS, we need to introduce the natural
symbolic space associated with the IFS. Suppose that $K$ is the attractor of
the IFS $\left\{F_{i}\right\}_{i=1}^{N}$. For $W=\{1,2,...,N\}$, let $W_n$ be
the set of words with length $n$ over $W$ and let $W^{\mathbb{N}}$ be the set
of all infinite words over $W$. Let $w=\mathrm{w_1w_2}...\in W^{\mathbb{N}}$. The
canonical projection $\pi:$ $W^{\mathbb{N}}\rightarrow K$ is defined by $%
\pi(w):=\bigcap\limits_{n\in \mathbb{N}^*} F_{\mathrm{w_1...w_n}}(K),$ where $%
F_{\mathrm{w_1...w_n}}:=F_{\mathrm{w_1}}\circ...\circ F_{\mathrm{w_n}}$. Then we can define the
critical set $\Gamma$ and the post-critical set $\mathcal{P}$ by
\begin{equation*}
	\Gamma =\pi^{-1}\left(\bigcup_{1 \leq i<j \leq N}\left(K_{i} \cap
	K_{j}\right)\right), \quad \mathcal{P}=\bigcup_{m \geq 1} \tau^{m}(\Gamma),
\end{equation*}
where $K_{i}=F_{i}(K)$, and $\tau$ is the left shift by one index on $W^{\mathbb{N}%
}$ (see \cite[Definition 1.3.13]{Kig01book}). We say the IFS is \emph{%
	post-critically finite} (p.c.f.) if $\mathcal{P}$ is finite. For any $w \in
W_n$, define
\begin{equation*}
	V_{0}=\pi(\mathcal{P}),\quad V_{n}=\bigcup_{w\in W_n} F_{w}\left(V_0\right),
	\quad V_{*}=\bigcup_{n \geq 1} V_{n}.
\end{equation*}
Then $K$ is the closure of $V_{*}$ and $V_{w}:=F_{w}\left(V_{0}\right)$ is a
cell of $V_{n}$. For $w\in W_n$, $$K_{w}:=F_{w}\left( K\right) $$ is called an $n$-cell of $K$.
The p.c.f. property gives, for distinct words $w, v$ of the same length,
\begin{align}
K_w\cap K_v=V_w\cap V_v. \label{Kwv}
\end{align}
 Without loss of generality, we can assume that \textrm{diam}%
$(K)=1$ (where `diam' denotes the diameter) by an affine transformation on $%
\{b_i\}_{i=1}^n$. From now on, we denote by $K$ a homogeneous p.c.f.
self-similar set that is connected  and has \textrm{diam}$(K)$=1.
Throughout the paper, we always assume that a
homogeneous p.c.f. self-similar set is connected, so we will omit
the term `connected'.

It is known
that a homogeneous p.c.f. IFS of the form (\ref{f_i}) satisfies the \emph{%
	open set condition} (OSC) \cite{DL08}, hence $K$ admits an $\mathcal{%
	H}^\alpha$-measure denoted by $\mu$ that is \emph{$\alpha$-regular},
namely, the measure of any metric ball $B(x, r):=\{y\in K:d(x,y)<r\}$ with $%
0<r\leq 1$ satisfies the inequality
\begin{align}
	C^{-1}r^{\alpha} \leq \mu(B(x, r)) \leq C r^{\alpha},  \label{alpha_r}
\end{align}
where $C\geq 1$ is a constant and $\alpha=\text{dim}_{H}(K)=-\log N /
\log\rho$.

For $\sigma>0$, we define seminorms $[u]_{B_{2,\infty}^{\sigma}}$ for $%
u\in L^2(K,\mu)$ by
\begin{align*}
	[u]_{B_{2,\infty}^{\sigma}}^2:=\sup_{n \geq 0} \rho^{- (2\sigma + \alpha)
		n} \int_K \int_{B (x,\rho^n)} |u (x) - u (y) |^2 d \mu (y) d \mu (x),
\end{align*}
and define $B_{2,\infty}^{\sigma}:=B_{2,\infty}^{\sigma}(K):=\{u\in
L^2(K,\mu):\|u\|_{B_{2,\infty}^{\sigma}}< \infty \}$ with the norm $\|u\|_{B_{2,\infty}^{\sigma}}:=\|u\|_{L^2(K,\mu)}+[u]_{B_{2,\infty}^{\sigma}} $,
 which is a Banach space.

For $n\in \mathbb{N}^+$ and a function $u$ on $V_n$, we define the primal energy by
\begin{equation*}
	E_n(u)=\sum_{w\in W_n}\ \sum_{x,y\in V_w}|u(x)-u(y)|^2,
\end{equation*}
and $E_0(u)= \sum_{x,y\in V_0}|u(x)-u(y)|^2$.
%For $2\sigma>\alpha$, the discrete critical Besov energy takes the form
%\begin{equation}\label{eq:besov-energy}
%	\mathcal{E}_{2, \infty}^{\sigma}(u)=\sup_{n\ge0}\rho^{-(2\sigma-\alpha)n}E_n(u).
%\end{equation}
According to \cite[Theorem 3.4]{GL20A}, we know that 
\begin{equation}\label{e.equiB}
\sup_{n\ge0}\rho^{-(2\sigma-\alpha)n}E_n(u)\asymp [u]_{B_{2,\infty}^{\sigma}}^2 \ \text{for $2\sigma>\alpha$.}
\end{equation}

 Let us now recall property~(E), originally introduced in \cite[Definition 5.1]{GL20A}.
\begin{definition}[property~(E)]\label{def:E}
	The attractor $K$ is said to satisfy property~\emph{(E)} at $\sigma>\alpha/2$ if there exists $C>0$ such that
	\begin{enumerate}[label=\textup{(\roman*)}]
		\item $E_0(u)\le C\rho^{-(2\sigma-\alpha)n}E_n(u)$ for every $u\in B_{2,\infty}^\sigma(K)$ and every $n\ge1$;
		\item every function on $V_0$ admits an extension to $B_{2,\infty}^\sigma(K)$.
	\end{enumerate}
\end{definition}
Set
\begin{equation}\label{e.sigma}
\sigma^*:=\sigma^*(K):=\sup\{\sigma>0:B_{2,\infty}^\sigma(K)\cap C(K)\text{ is dense in }C(K)\}.
\end{equation}
Whenever property (E) holds at $\sigma$, \cite[Proposition 5.2]{GL20A} forces $\sigma=\sigma^*$, and we have the following. 
\begin{proposition}[{see \cite[proof of Theorem 5.3]{GL20A}}]\label{p.ass}
Suppose $K$ is a p.c.f. self-similar set and has property (E). Then
$K$ admits a local regular self-similar Dirichlet form $(\E,\F)$ such that 
\begin{equation}\label{Ass}
  \F=B_{2,\infty}^{\sigma^*}(K),\qquad
\E(u,u)\asymp\sup_{n\ge0}\rho^{-(2\sigma^*-\alpha)n}E_n(u).
\end{equation}
\end{proposition}

%From now on, when $K$ is a p.c.f. self-similar set and has property (E), we always 

%Moreover, \cite[Theorem~5.3]{GL20A} produces a local regular self-similar Dirichlet form $(\E,\F)$ on $L^2(K,\mu)$ that satisfies
%\begin{equation}\label{eq:energy-comparison}
%	\F=B_{2,\infty}^{\sigma^*}(K),\qquad
%	\E(u,u)\asymp  \mathcal{E}_{2, \infty}^{\sigma^*}(u).
%\end{equation}
%This motivates the following core assumption, which underpins our analysis.

For any $x,y \in K$, the effective resistance $R(x,y)$ of $(\E,\F)$ is defined by
\begin{align}
	R(x,y)&=\sup\left\{\frac{|u(x)-u(y)|^2}{\E(u,u)}:
	u\in\F,\ \E(u,u)>0\right\}\notag \\
	&=\left(\inf\{\E(u,u): u(x)=1,u(y)=0,u\in \F\}\right)^{-1}.\label{def_eff}
\end{align}

\subsection{Heat kernel estimates}

Let $(X,d,m)$ be a metric measure space, $V(x,r)=m(B(x,r))$, and let $(\E,\F)$ be a local regular Dirichlet form with heat kernel $p_t(x,y)$.  For $\beta>1$, we say that the heat kernel estimate $\mathrm{HKE}(\beta)$ is satisfied if there exist positive constants $C_1,C_2,C_3$ such that, for all $t>0$ and $m$-almost every $x,y\in X$,
\begin{align}
 p_t(x,y)&\le \frac{C_1}{V(x,t^{1/\beta})}
 \exp\!\left[-C_2\left(\frac{d(x,y)^\beta}{t}\right)^{1/(\beta-1)}\right],\label{eq:uhk}\tag{UHK}\\
 p_t(x,y)&\ge \frac{C_3}{V(x,t^{1/\beta})}
 \quad\text{if }d(x,y)\le\delta t^{1/\beta},\label{eq:nle}\tag{NLE}
\end{align}
where $\delta \in (0,1)$ is a small constant. We say that $\mathrm{HKE}_{\mathrm{f}}(\beta)$ is satisfied when \eqref{eq:nle} is replaced by the full lower estimate
\begin{equation}\label{eq:lhk}
 p_t(x,y)\ge \frac{C_3}{V(x,t^{1/\beta})}
 \exp\!\left[-C_4\left(\frac{d(x,y)^\beta}{t}\right)^{1/(\beta-1)}\right].\tag{LHK}
\end{equation}
The following chain condition is important for deducing \eqref{eq:lhk} on specific spaces.
\begin{definition}[Chain condition]\label{def:chain}
We say that a metric space $(X,d)$ satisfies the chain condition if there is $C\ge1$ such that, for every $x,y\in X$ and $n\ge1$, one can find a sequence of points $x=x_0,x_1,\ldots,x_n=y$ such that 
$$
 d(x_{k-1},x_k)\le C\frac{d(x,y)}n,
 \qquad 1\le k\le n.
$$
\end{definition}

Given \eqref{alpha_r}, $\mathrm{HKE}(\beta)$ together with the chain condition yields $\mathrm{HKE}_{\mathrm f}(\beta)$ (see \cite[Section~6]{GT12}). Conversely, the full two-sided estimate implies the chain condition in the settings considered here; see \cite{Mur20}.

Now we can state our main theorem.
\begin{theorem}\label{thm:main}
	Let $K$ be a connected homogeneous p.c.f. self-similar set satisfying property (E) and let $d$ be the Euclidean metric on $K$. Then:
	\begin{enumerate}[label=\textup{(\roman*)}]
		\item $K$ admits a local regular self-similar Dirichlet form ($\E,\F$) such that
\begin{equation}\label{eq:resistance}
 C^{-1}d(x,y)^{2\sigma^*-\alpha}\le R(x,y)
 \le Cd(x,y)^{2\sigma^*-\alpha},\qquad x,y\in K.
\end{equation}
		\item If $(K,d)$ satisfies the chain condition, then ($\E,\F$) satisfies $\mathrm{HKE}_{\mathrm f}(2\sigma^*)$ with respect to  $d$.
	\end{enumerate}
\end{theorem}
We will prove Theorem \ref{thm:main} in Section \ref{sec:prove}. %We give the resistance estimates to obtain heat kernel estimates on homogeneous p.c.f. self-similar sets. 
If we want to apply Theorem \ref{thm:main} to a specific p.c.f. fractal set to obtain full two-sided heat kernel estimates, we need to verify property (E) and the chain condition. In Section \ref{sec:chain}, we provide an equivalent characterization for verifying the chain condition, on the basis of which we will be able to verify the chain condition more intuitively. Moreover, in Section \ref{sec:examples}, we use this equivalent characterization of the chain condition to verify whether it holds, thereby obtaining full two-sided heat kernel estimates for the 21-map Vicsek cross.

\section{Proof of Theorem \ref{thm:main}}\label{sec:prove}
%\subsection{Resistance and heat kernel estimates}\label{sec:resistance}

Inspired by \cite[Theorem 3.2]{GLQ24}, we first prove Theorem~\ref{thm:main} (i) .  The upper resistance estimate follows immediately from the Morrey--Sobolev inequality.  The lower estimate requires a uniformly controlled separating function.

\begin{proposition}[\text{Morrey--Sobolev inequality, see \cite[Inequality (3.9)]{GL20A}}]\label{prop:morrey}
Let $2\sigma>\alpha$.  Every $u\in B_{2,\infty}^\sigma(K)$ has a continuous version satisfying
\begin{equation}\label{eq:morrey}
 |u(x)-u(y)|^2\le C d(x,y)^{2\sigma-\alpha}
 \sup_{n\ge0}\rho^{-(2\sigma-\alpha)n}E_n(u).
\end{equation}
\end{proposition}

If the IFS $\{F_i\}_{i=1}^N$ in \eqref{f_i} has the p.c.f. property, then it satisfies condition (H), that is, there exists $c_0 > 0$ such that for any integer $m \geq 1$ and any two words $\omega$ and $\omega'$ of length $m$, 
$K_\omega \cap K_{\omega'} = \emptyset$ if and only if $\operatorname{dist}(K_\omega, K_{\omega'}) \geq c_0 \rho^m$.  
Equivalently, $d(x, y) < c_0 \rho^n$ implies that $x$ and $y$ lie in the same or neighbouring $n$-cells. 

Using Proposition \ref{prop:morrey} and condition (H), we present
% adapted from the proof of \cite[Theorem 3.2]{GLQ24}.
\begin{proof}[\textbf{Proof of Theorem \ref{thm:main} (i)}]
	By Proposition \ref{p.ass}, $K$ admits a local regular self-similar Dirichlet form ($\E,\F$) such that \eqref{Ass} holds. Then by \eqref{def_eff} and Proposition \ref{prop:morrey}, we obtain $R(x,y)\le Cd(x,y)^{2\sigma^*-\alpha}$.
	
	Next, we prove the reverse inequality. For each two-value function on $V_0$ (called binary pattern) $a: V_0 \to \{0, 1\}$, we can choose an extension $h_a \in B_{2,\infty}^{\sigma_2^*}$ by property (E)(ii). We truncate $h_a$ to [0, 1], and
choose the constant extension for $a\equiv 0$ or $a\equiv1$ on $V_0$. Since the cardinality of patterns $a: V_0 \to \{0, 1\}$ is $2^{|V_0|}$, we know by \eqref{e.equiB} that
\begin{equation}\label{eq:D-def}
 D := \max_{a: V_0 \to \{0,1\}} \sup_{k \ge 0} \rho^{-(2\sigma^*-\alpha) k} E_k(h_a) < \infty.
\end{equation}

	Fix $x \neq y$,  choose $m \ge 1$ so that $2\rho^m < d(x,y) \le 2\rho^{m-1}$.
	Choose an $m$-cell $K_w$ containing $x$. Define the function $g$ on $V_m$ by
\begin{equation}\label{e.defg}
g(z)=
\begin{cases}
1, &\text{if } z\in V_w,\\
0, &\text{if } z\in V_m\setminus V_w.
\end{cases}
\end{equation}
Define the value of the function $u$ on the $m$-cell $K_v$ by $u|_{K_v} = h_{g \circ F_v|_{V_0}} \circ F_v^{-1}$. By the p.c.f. property, $u$ is well-defined on $K$. Moreover, $u=1$ on $K_w$, so $u(x)=1$. If an $m$-cell $K_v$ contains $y$, then $K_v\cap K_w=\emptyset$; otherwise
$d(x,y)\le 2\rho^{m}$, a contradiction. Therefore $u=0$ on $K_v$, and consequently $u(y) = 0$.

It remains to estimate the energy of $u$. At a fixed level, a point belongs to at most $\#V_0$ distinct cells. Hence by \eqref{e.defg}, at most $(\#V_0)^2$ $m$-cells have a non-constant boundary pattern. For $k \ge 0$, by \eqref{eq:D-def}, we obtain 
\begin{equation}\label{eq:Emk-bound}
E_{m+k}(u) = \sum_{v\in W_m} E_k(h_{g \circ F_v|_{V_0}})
\le (\#V_0)^2 D\rho^{(2\sigma^{*}-\alpha)k}.
\end{equation}

For $j<m$, since $V_j\subset V_m$, we have $u|_{V_j}=g|_{V_j}$. Thus $u$ can be nonzero on $V_j$ only at the points of $V_j\cap V_w$.  Each point of $V_j$ belongs to at most $\#V_0$ cells of level $j$. Hence the number of $j$-cells meeting $V_j\cap V_w$ is at most $\#V_0^2$. For each such cell $K_v$, its boundary $V_v$ has $\#V_0$ points, and therefore
$$
\sum_{x,y\in V_v}|u(x)-u(y)|^{2}\le (\#V_0)^{2},
$$
which gives 
\begin{equation}\label{eq:Ej-bound}
E_j(u) \le (\#V_0)^4 \quad \text{for $j<m$}.
\end{equation}
Combining \eqref{Ass}, \eqref{eq:Emk-bound} and \eqref{eq:Ej-bound}, we get
$$
\mathcal{E}(u) \leq C_1 \sup_{n\geq0}\rho^{-(2\sigma^*-\alpha)} E_n(u) \le C_2 \rho^{-(2\sigma^*-\alpha) m}.
$$

Since $u(x)=1$ and $u(y)=0$, by \eqref{def_eff}, we obtain
	$$
	R(x, y) \ge\frac{|u(x)-u(y)|^{2}}{\mathcal{E}(u)}\ge C_3 \rho^{(2\sigma^*-\alpha) m} \ge C_4 d(x,y)^{2\sigma^*-\alpha}.
	$$
 This completes the proof.
\end{proof}

\begin{proof}[\textbf{Proof of Theorem \ref{thm:main} (ii)}]
Given that $2\sigma^*>\alpha$ and that $\mu$ is $\alpha$-Ahlfors regular, $\mu$ satisfies condition $\mathrm{SVR}(\Phi,\Psi)$ in \cite{Yan3} with $\Phi: r\to r^\alpha$ and $\Psi: r\to r^{2\sigma^*}$. By Theorem \ref{thm:main} (i), $K$ admits a local regular self-similar Dirichlet form ($\E,\F$) such that \eqref{eq:resistance} holds, that is, condition $\mathrm{R}(\Phi,\Psi)$ in \cite{Yan3}. Therefore, using \cite[Theorem 2.3]{Yan3} with $p=2$, we have that the Poincar\'e inequality, the cutoff Sobolev inequality, and the capacity upper bound hold. Furthermore, by \cite[Theorem 1.1]{Eir26} and \cite[Remark 1.3 (iv)]{Che26}, we obtain the two-sided estimate $\mathrm{HKE}_{\mathrm f}(2\sigma^*)$ with respect to $d$. 
\end{proof}

\section{The chain condition}\label{sec:chain}

%We now give a criterion that reduces the chain condition to finitely many boundary pairs.
In this section, we establish the chain criterion and its finite graph approximation. We first recall the definition of a rectifiable curve.

\begin{definition}(\cite[Definition 2.3.1]{BBI01book})
	Let $(X, d)$ be a metric space and $\gamma$ be a path in $X$, i.e., a continuous map $\gamma: [a, b] \to X$. Consider a \textit{partition} $Y$ of $[a, b]$, that is, a finite collection of points $Y = \{y_0, \dots, y_N\}$ such that 
	$$
	a = y_0 \leq y_1 \leq y_2 \leq \dots \leq y_N = b.
	$$
	The supremum of the sums
	$$
	\Sigma(Y) = \sum_{i=1}^N d(\gamma(y_{i-1}), \gamma(y_i)).
	$$
	over all the partitions $Y$ is called the \textit{length} of $\gamma$ (with respect to the metric $d$) and denoted $\text{len}_d(\gamma)$. A curve is said to be \textit{rectifiable} if its length is finite.
\end{definition}

Denote the length of word $w\in \cup_{i=1}^\infty W_n$ by $|w|$. We need the following.
\begin{lemma}\label{lem:boundary}
	Assume that every pair of distinct points $p,q\in V_0$ can be joined in $K$ by a rectifiable curve. For each ordered pair $(p,q)$, fix one such curve $\gamma_{p,q}$ and set
	$$
	L_0=\max_{p,q\in V_0}\operatorname{len}_{d}(\gamma_{p,q}).
	$$
	Then, for every word $w$, every $z\in V_w$, and every $x\in K_w$, there exists a rectifiable curve in $K_w$ joining $z$ to $x$ whose length is at most
	\begin{equation*}
		\frac{NL_0\rho}{1-\rho}\rho^{|w|}.
	\end{equation*}
\end{lemma}

\begin{proof}
Let \(\Gamma\) be the intersection graph of 1-cells. Its vertices are the \(N\) $1$-cells \(K_1, \dots, K_N\), and two vertices are connected by an edge if the corresponding cells intersect. Since \(K\) is connected, \(\Gamma\) is connected.

Fix a word \(w\) of length \(n\), and fix \(z \in V_w\) and \(x \in K_w\). Let \(\sigma \in W^{\mathbb{N}}\) be the address of \(x\), so that
\[
\{x\} = \bigcap_{k \ge 0} K_{w_k}, \qquad w_k := w \sigma|_k,
\]
where \(\sigma|_k\) denotes the first \(k\) letters of \(\sigma\) and \(w_0 = w\). 
Let \(z_0 = z\). We construct a sequence of points \(\{z_k\}_{k \ge 1}\) such that \(z_k \in V_{w_k}\) and the curve connecting \(z_{k-1}\) to \(z_k\) lies entirely inside \(K_{w_{k-1}}\), with length at most \(N L_0 \rho^{n+k}\).

Suppose \(z_{k-1} \in V_{w_{k-1}}\) is given. Since \(x \in K_{w_k} \subset K_{w_{k-1}}\), the cell \(K_{w_k}\) is one of the \(N\) subcells of \(K_{w_{k-1}}\). Let \(C_0 = K_{w_{k-1}}\) and \(C_m = K_{w_k}\). By the connectivity of \(\Gamma\), there exists a simple path in \(\Gamma\) joining \(C_0\) to \(C_m\):
\[
C_0 = K_{w_{k-1}}, \quad C_1, \quad \dots, \quad C_m = K_{w_k},
\]
where \(m \le N\). For each \(j=1,\dots,m\), let \(v_{j-1}\) be the word such that \(C_{j-1} = K_{v_{j-1}}\). Since \(C_{j-1}\) is a subcell of \(K_{w_{k-1}}\), we have \(|v_{j-1}| = n+k\). Also, \(C_{j-1}\) intersects \(C_j\), so they share a common boundary point. Choose \(y_j \in C_{j-1} \cap C_j \subset V_{w_{k-1}}\) for \(j=1,\dots,m\), with \(y_0 = z_{k-1}\) and \(y_m = z_k\). (Note that \(y_m \in V_{w_k}\) since \(C_m \cap C_{m-1} \subset V_{w_k}\) by \eqref{Kwv}.)

For each pair \((y_{j-1}, y_j)\), both points lie on the boundary of \(C_{j-1} = F_{v_{j-1}}(K)\). Thus, there exist \(p,q \in V_0\) such that \(y_{j-1} = F_{v_{j-1}}(p)\) and \(y_j = F_{v_{j-1}}(q)\). The curve \(F_{v_{j-1}}(\gamma_{p,q})\) connects \(y_{j-1}\) to \(y_j\) inside \(C_{j-1}\). Its length is at most \(\rho^{|v_{j-1}|} L_0 = \rho^{n+k} L_0\). 
Summing over \(j=1,\dots,m\), the curve from \(z_{k-1}\) to \(z_k\) has length at most
\(m \rho^{n+k} L_0 \le N L_0 \rho^{n+k}\).

Since \(x \in K_{w_k}\) and \(\operatorname{diam}(K_{w_k}) = \rho^{n+k} \operatorname{diam}(K) \to 0\) as \(k \to \infty\), we have \(z_k \to x\). Therefore, the total length from \(z\) to \(x\) is bounded by
\[
\sum_{k=1}^{\infty} N L_0 \rho^{n+k} 
= N L_0 \rho^{n+1} \sum_{k=0}^{\infty} \rho^k 
= \frac{N L_0 \rho}{1-\rho} \rho^n= \frac{N L_0\rho}{1-\rho} \rho^{|w|}.
\]
This completes the proof.
\end{proof}

\begin{theorem}\label{thm:chain-criterion}
Let $K$ be a homogeneous p.c.f. self-similar set. The following are equivalent:
\begin{enumerate}[label=\textup{(\roman*)}]
 \item the Euclidean metric on $K$ satisfies the chain condition;
 \item $K$ is quasiconvex in the Euclidean metric $d$, i.e., there exists a constant $Q \ge 1$ such that for every $x, y \in K$, there is a rectifiable curve $\gamma \subset K$ joining $x$ to $y$ with $\operatorname{len}_d(\gamma) \le Q d(x, y)$;
 \item every pair of points in $V_0$ can be joined in $K$ by a rectifiable curve.
\end{enumerate}
If \textup{(iii)} holds, one may take
\begin{equation}\label{eq:Q}
 Q=\max\left\{1,\frac{2NL_0}{c_0(1-\rho)}\right\}
\end{equation}
as a quasiconvexity constant.
\end{theorem}

\begin{proof}
We first show the implication $(ii) \Rightarrow (i)$. Indeed, fix $x, y \in K$ and an integer $n \ge 1$. By quasiconvexity, there exists a rectifiable curve $\gamma$ joining $x$ to $y$ with $\operatorname{len}_d(\gamma) \le Q d(x, y)$. 
Subdivide $\gamma$ into $n$ sub-arcs of equal length and denote the endpoints by $x = x_0, x_1, \dots, x_n = y$. 
Since the Euclidean distance between any two points is bounded by the length of the sub-arc, we have
$$
d(x_{k-1}, x_k) \le \frac{\operatorname{len}_d(\gamma)}{n} \le Q \frac{d(x, y)}{n}. 
$$
This verifies the inequality in Definition 2.3 with $C=Q$, proving the chain condition.

If (i) holds, compactness and \cite[Proposition~A.1]{KM20} give a geodesic metric bi-Lipschitz equivalent to $d$.  A geodesic in that metric is a rectifiable curve, so (iii) follows.

Assume (iii) holds. Denote by $A = \frac{NL_0\rho}{1-\rho}$ the constant from Lemma \ref{lem:boundary}. Let $x, y \in K$ with $x \neq y$. 
If $d(x,y) \ge c_0$, by Lemma \ref{lem:boundary}, there exists a curve $\gamma$ joining $x$ to $y$ of length at most $2A$. Consequently,
$$
\operatorname{len}_d(\gamma) \le 2A \le \frac{2A}{c_0} d(x,y). 
$$

Now suppose $d(x,y) < c_0$. Choose an integer $n \ge 0$ such that
$$
c_0\rho^{n+1} \le d(x,y) < c_0\rho^n.
$$
Let $K_w$ and $K_v$ be the $n$-cells containing $x$ and $y$, respectively. By condition (H), these cells cannot be disjoint. If $w \neq v$, choose $z \in K_w \cap K_v = V_w \cap V_v$. If $w = v$, choose any $z \in V_w$. In either case, Lemma \ref{lem:boundary} yields a curve from $x$ to $z$ and a curve from $z$ to $y$, each of length at most $A\rho^n$. Concatenating them produces a curve $\gamma$ from $x$ to $y$ with total length at most $2A\rho^n$. Since $c_0\rho^{n+1} \le d(x,y)$, we obtain
$$
\operatorname{len}_d(\gamma) \le 2A\rho^n = \frac{2A}{c_0\rho} (c_0\rho^{n+1}) \le \frac{2A}{c_0\rho} d(x,y) = \frac{2NL_0}{c_0(1-\rho)} d(x,y).
$$
Combining both cases, this proves (ii) with the quasiconvexity constant $Q$ given by \eqref{eq:Q}.
\end{proof}

Assume that every two points of $K$ can be joined by a rectifiable curve. Define
\begin{equation}\label{eq:length-metric}
	d_{\mathrm{len}}(x,y)=\inf\{ \text{len}_{d}(\gamma) : \gamma \text{ is a rectifiable curve in } K \text{ joining } x \text{ to } y \},
\end{equation}
with $ d_{\mathrm{len}}(p,q) = +\infty $ if no such curve exists. By Theorem \ref{thm:chain-criterion}, 
when $(K,d)$ satisfies the chain condition, $d_{\mathrm{len}}$ is finite and
\begin{equation}\label{eq:bilip-length}
	d(x,y)\le d_{\mathrm{len}}(x,y)\le C d(x,y)
\end{equation}
for some $C\ge1$. 

\begin{corollary}
	Let $K$ be a connected homogeneous p.c.f. self-similar set satisfying property (E). If $(K,d)$ satisfies the chain condition, then ($\E,\F$) satisfies $\mathrm{HKE}_{\mathrm f}(2\sigma^*)$ with respect to $d_{\mathrm{len}}$.
\end{corollary}

\begin{proof}
By Theorem \ref{thm:main} (ii),  we know that ($\E,\F$) satisfies $\mathrm{HKE}_{\mathrm f}(2\sigma^*)$ with respect to  $d$. Using \eqref{eq:bilip-length}, \eqref{alpha_r}, and the stability of the estimates under a bi-Lipschitz change of metric,  we extend the conclusion from $d$ to $d_{\mathrm{len}}$.
\end{proof}

By Theorem \ref{thm:chain-criterion}(iii), it suffices to check the edges of any connected graph on $V_0$ (e.g., a spanning tree). For $n \ge 0$, define the discrete graphs on $V_n$ by
\begin{equation}\label{e.mg}
G_n = (V_n, e_n), \quad \text{with the edge set }e_n:=\bigl\{ e_{w,p,q}:\ w\in W_n,\ p,q\in V_0,\ p\neq q \bigr\},
\end{equation}
where each edge $e_{w,p,q}$ joins $F_w(p)$ and $F_w(q)$.

For any $e_{w,p,q}\in e_n$, its Euclidean length is $d(F_w(p),F_w(q))$. Let $\delta_n$ denote the shortest-path distance in $G_n$ under the Euclidean metric $d$. Then we have:
\begin{lemma}\label{thm:distance-limit}
	For every $ p,q \in V_0 $, the sequence $ \delta_n(p,q) $ is nondecreasing and
	\begin{equation}\label{eq:distance-limit}
		d_{\mathrm{len}}(p,q) = \lim_{n\to\infty} \delta_n(p,q) = \sup_{n\ge0} \delta_n(p,q),
	\end{equation}
	where $ +\infty $ is allowed. 
\end{lemma}

\begin{proof}
	
	By the definition of $\delta_{n+1}(p,q)$ as an infimum, for any $\epsilon > 0$, there exists a path in $G_{n+1}$ joining $p$ and $q$ whose total length $L$ satisfies $L < \delta_{n+1}(p,q) + \epsilon$. 
	Split this path at its successive visits to $V_n$ and replace each sub-path by the corresponding edge in $G_n$. This yields a path in $G_n$ joining $p$ and $q$. By the triangle inequality, its total length does not exceed $L$. 
	Since $\delta_n(p,q)$ is the infimum of all path lengths in $G_n$, we have $\delta_n(p,q) \le L < \delta_{n+1}(p,q) + \epsilon$. Letting $\epsilon \to 0^+$ yields $\delta_n(p,q) \le \delta_{n+1}(p,q)$.

	Let $ \gamma: [0,1] \to K $ be rectifiable from $ p $ to $ q $ and set $ \varepsilon_n:=\min\{d(v,w) : v,w \in V_n, v \neq w\}$.  Since $V_n$ is finite, $\varepsilon_n >0$. We construct a finite sequence of vertices $v_0, v_1, \dots, v_m$ in $V_n$ and $0 = t_0 < t_1 < \dots < t_m = 1$ as follows.
Let $v_0 = p$. 
For $i \ge 0$, define $t_{i+1} := \inf\{ t > t_i : \gamma(t) \in V_n \setminus \{v_i\} \}$,
and set $v_{i+1} := \gamma(t_{i+1})$. 
Since $\gamma$ is continuous and $V_n$ is a finite set, this process is well-defined. 
Assume that we have already selected $m$ vertexes. By construction, $v_{i+1} \neq v_i$, and thus $d(v_i, v_{i+1}) \ge \varepsilon_n$.
Because $\gamma$ is rectifiable, we have
\begin{equation}\label{e.mlen}
\sum_{i=1}^m d(v_{i-1}, v_i) \le \operatorname{len}_d(\gamma) < \infty.
\end{equation}
Hence $m$ is bounded by $\operatorname{len}_d(\gamma)/\varepsilon_n$. Therefore, this process must terminate at $q$, i.e., $v_m = q$ for some $m$.

For each $i=1,\dots,m$, the curve segment $\gamma|_{[t_{i-1}, t_i]}$ starts at $v_{i-1}$, ends at $v_i$, and does not meet $V_n \setminus \{v_{i-1}\}$ in its interior. 
By the p.c.f. property, it must lie entirely within a single $n$-cell $K_{w_i}$. 
Consequently, $v_{i-1}$ and $v_i$ are boundary vertices of $K_{w_i}$, and hence they are joined by an edge $e_i$ in $G_n$, which yields $ \delta_n(p,q) \le \operatorname{len}_d(\gamma) $ by \eqref{e.mlen}. Taking the supremum over $ n $ and the infimum over $ \gamma $, we obtain
\begin{equation}\label{e.delta1}
 \sup_{n\ge0} \delta_n(p,q) \le d_{\mathrm{len}}(p,q).
\end{equation}
	
On the other hand, assume $ D := \sup_{n\ge0} \delta_n(p,q) < \infty $. For each $n\ge0$, choose a shortest path $P_n=(x_0^{(n)},x_1^{(n)},\dots,x_{k_n}^{(n)})$
in $G_n$ joining $x_0^{(n)}=p$ to $x_{k_n}^{(n)}=q$ such that
$x_i^{(n)}\in V_n$ and
$$
\sum_{i=1}^{k_n} d(x_i^{(n)},x_{i-1}^{(n)})= \delta_n(p,q) \le D.
$$

Connect $x_{i-1}^{(n)}$ to $x_i^{(n)}$ by the straight line segment $\overline{x_{i-1}^{(n)}x_i^{(n)}}$. This yields a polygonal line
$\gamma_n := \bigcup_{i=1}^{k_n} \overline{x_{i-1}^{(n)}x_i^{(n)}}$ with
$\operatorname{len}(\gamma_n) = \delta_n(p,q)$. Parameterize $\gamma_n$ by arc length and obtain a $1$-Lipschitz map $f_n:[0,\delta_n(p,q)]\to\mathbb R^d$ such that
$$
f_n(0)=p,\qquad f_n(\delta_n(p,q))=q.
$$

Since $\delta_n(p,q)\le D$, extend $f_n$ constantly to $[0,D]$ by setting
\begin{align}
\widetilde f_n:[0,D]\to\mathbb R^d,
\qquad
\widetilde f_n(t)=
\begin{cases}
f_n(t), & 0\le t\le \delta_n,\\[2mm]
q, & \delta_n<t\le D.
\end{cases}
\end{align}
Then $\widetilde f_n$ is still $1$-Lipschitz with $\widetilde f_n(0)=p$ and $\widetilde f_n(D)=q$. 

For any $t\in[0,D]$, the point $\widetilde f_n(t)$ lies on some segment $\overline{x_{i-1}^{(n)}x_i^{(n)}}$, and the two endpoints of this segment belong to the same $n$-cell $K_w$. Hence
$$
\operatorname{dist}\bigl(\widetilde f_n(t),K\bigr)
\le \bigl|\widetilde f_n(t)-x_{i-1}^{(n)}\bigr|
\le \bigl|x_i^{(n)}-x_{i-1}^{(n)}\bigr|
\le \operatorname{diam}(K_w)
\le \rho^n\operatorname{diam}(K)\to 0
$$
as $n\to \infty$. By the Arzel\`{a}-Ascoli theorem, there exists a subsequence $\widetilde f_{n_k}$ converging uniformly on $[0,D]$ to some $1$-Lipschitz map $f:[0,D]\to\mathbb R^d$ with $f(0)=p$ and $f(D)=q$. Since $K$ is closed and $\operatorname{dist}(\widetilde f_{n_k}(t),K)\to0$, the limit satisfies $f(t)\in K$ for all $t\in[0,D]$. Consequently,
$$
d_{\mathrm{len}}(p,q)\le D= \sup_{n\ge0}\delta_n(p,q).
$$
Combining with \eqref{e.delta1} yields \eqref{eq:distance-limit}. 
\end{proof}

%\begin{remark}
%Let $K$ satisfy the equivalent conditions in Theorem \ref{thm:chain-criterion} with quasiconvexity constant $Q$. Then every pointed metric blow-up $(K_\infty, d_\infty, q_0)$ (at the end of Section \ref{sec:blowup}) satisfies the Euclidean chain condition, with a constant depending only on $Q$. \end{remark}

By Theorem \ref{thm:chain-criterion} and Lemma \ref{thm:distance-limit}, the chain condition holds if and only if
\begin{align}
	\sup_{n\ge0} \delta_n(p,q) < \infty \quad \text{for every } p,q \in V_0.
	\label{d_n}
\end{align}
In Section \ref{sec:examples}, we use \eqref{d_n} to verify whether the chain condition holds.

\section{Examples}\label{sec:examples}

Motivated by the local regular Dirichlet forms constructed on p.c.f. self-similar fractals in \cite{GL20A,GL20B}, we study heat kernel estimates on such fractals. In this section, we apply our main theorem to the two non-nested fractals from \cite{GL20A,GL20B}.

Before this, we recall the definition of the effective resistance \(R_n\) and the renormalization factor. For any \(n \geq 0\), we know by \cite[Theorem 2.1.6]{Kig01book} that there exists  an effective resistance \(R_n(p,q)\) for \(p,q \in V_0\) such that for function $u$ in $V_0$,
\begin{equation*}
    \min \{E_n[v] \Big| \ v: V_n \to \mathbb{R}, \, v|_{V_0} = u\} = \sum_{p,q \in V_0} \frac{1}{R_n(p,q)} |u(p) - u(q)|^2.
\end{equation*}
In the well-studied self-similar case where the effective resistance scales as 
\begin{equation}\label{e.Rn}
R_n(p,q) \asymp \lambda^n \ \text{for distinct }p,q \in V_0, \qquad \lambda > 1,
\end{equation}
we have \(\lambda E_{n+1}[u] = E_n[u]\) (see \cite[Remark 2 on Page 635]{GL20A}). In this case, \(\lambda^{-1}\) is called the \emph{renormalization factor} of the energy form. 

If \eqref{e.Rn} holds, by \cite[Theorem 1.5]{GL20A} and \cite[Remark 2 on Page 635]{GL20A}, taking piecewise harmonic extensions and choosing \(\sigma\) such that
\begin{equation}\label{e.exp}
 \rho^{-(2\sigma - \alpha)} = \lambda,
\end{equation}
implies that \(K\) satisfies property (E). Indeed, the critical exponent $\sigma^*$ satisfies \eqref{e.exp} by \cite[Proposition 5.2]{GL20A}; that is, $\sigma^*=\frac{1}{2}\left(\frac{\log \lambda}{\log \rho^{-1}}+\alpha\right)$.

\subsection{The 21-map Vicsek cross}

In $\mathbb{R}^2$, let $p_1 = (0, 0)$, $p_2 = (1, 0)$, $p_3 = (1, 1)$, $p_4 = (0, 1)$ be the four corners of the unit square. Divide the unit square into a mesh of sub-squares of size $1/9$, and pick $21$ sub-squares as shown in Figure \ref{fig5}. Let $\{F_i\}_{i=1}^{21}$ be the IFS on $\mathbb{R}^2$ with
\begin{equation}
	F_i(x) = \frac{1}{9}(x-a_i) + a_i,  \qquad 1\leq i \leq 21.
\end{equation}
where $a_i\in \mathbb{R}^2$. The \emph{$21$-map Vicsek cross} $K_1=\bigcup_{i=1}^{21} F_i(K_1)$ is a p.c.f. self-similar set with boundary $V_0=\{p_1,p_2,p_3,p_4\}$, which is not a nested fractal (see the definition of nested fractals in \cite{Kum93}).

\begin{figure}[htbp]
	\centering
	\subfloat[(1) the first level of $K_1$]{
		\begin{tikzpicture}[scale=0.5]
			\draw[fill=black] (0,0)--(1,0)--(1,1)--(0,1)--cycle;
			\draw[fill=black] (1,1)--(2,1)--(2,2)--(1,2)--cycle;
			\draw[fill=black] (2,2)--(3,2)--(3,3)--(2,3)--cycle;
			\draw[fill=black] (3,3)--(4,3)--(4,4)--(3,4)--cycle;
			\draw[fill=black] (4,4)--(5,4)--(5,5)--(4,5)--cycle;
			\draw[fill=black] (5,5)--(6,5)--(6,6)--(5,6)--cycle;
			\draw[fill=black] (6,6)--(7,6)--(7,7)--(6,7)--cycle;
			\draw[fill=black] (7,7)--(8,7)--(8,8)--(7,8)--cycle;
			\draw[fill=black] (8,8)--(9,8)--(9,9)--(8,9)--cycle;
			\draw[fill=black] (8,0)--(9,0)--(9,1)--(8,1) --cycle;
			\draw[fill=black] (7,1)--(8,1)--(8,2)--(7,2)--cycle;
			\draw[fill=black] (6,2)--(7,2)--(7,3)--(6,3)--cycle;
			\draw[fill=black] (5,3)--(6,3)--(6,4)--(5,4)--cycle;
			\draw[fill=black] (4,4)--(5,4)--(5,5)--(4,5)--cycle;
			\draw[fill=black] (3,5)--(4,5)--(4,6)--(3,6)--cycle;
			\draw[fill=black] (2,6)--(3,6)--(3,7)--(2,7)--cycle;
			\draw[fill=black] (1,7)--(2,7)--(2,8)--(1,8)--cycle;
			\draw[fill=black] (0,8)--(1,8)--(1,9)--(0,9)--cycle;
			\draw[fill=black] (2,8)--(3,8)--(3,9)--(2,9)--cycle;
			\draw[fill=black] (3,7)--(4,7)--(4,8)--(3,8)--cycle;
			\draw[fill=black] (5,7)--(6,7)--(6,8)--(5,8)--cycle;
			\draw[fill=black] (6,8)--(7,8)--(7,9)--(6,9)--cycle;
			\node[circle, fill=black, inner sep=0.1pt, label=left:{$p_1$}] (x) at (0,0) {};	
			\node[circle, fill=black, inner sep=0.1pt, label=right:{$p_2$}] (x) at (9,0) {};
			\node[circle, fill=black, inner sep=0.1pt, label=left:{$p_4$}] (x) at (0,9) {};	
			\node[circle, fill=black, inner sep=0.1pt, label=right:{$p_3$}] (x) at (9,9) {};		
		\end{tikzpicture}
	}\hspace{40pt}
	\subfloat[(2) the second level of $K_1$]{
		\begin{tikzpicture}[scale=0.5]
			% 第一层（Level 1）的21个黑方块的中心坐标（左下角坐标+0.5）
			\def\levelOneBlocks{
				% 主对角线（9个）
				{0,0}, {1,1}, {2,2}, {3,3}, {4,4}, {5,5}, {6,6}, {7,7}, {8,8},
				% 副对角线（8个）
				{8,0}, {7,1}, {6,2}, {5,3}, {3,5}, {2,6}, {1,7}, {0,8},
				% 额外4个
				{2,8}, {3,7}, {5,7}, {6,8}
			}
			
			% 第一层黑方块的原图黑方块左下角坐标集合
			\def\originalBlocks{
				% 主对角线（9个）
				{0,0}, {1,1}, {2,2}, {3,3}, {4,4}, {5,5}, {6,6}, {7,7}, {8,8},
				% 副对角线（8个）
				{8,0}, {7,1}, {6,2}, {5,3}, {3,5}, {2,6}, {1,7}, {0,8},
				% 额外4个
				{2,8}, {3,7}, {5,7}, {6,8}
			}
			
			% 绘制第二层（Level 2）的所有黑方块
			\foreach \i/\j in {0/0,1/1,2/2,3/3,4/4,5/5,6/6,7/7,8/8,
				8/0,7/1,6/2,5/3,3/5,2/6,1/7,0/8,
				2/8,3/7,5/7,6/8} {
				% 对每个第一层黑方块，遍历所有原图黑方块
				\foreach \I/\J in {0/0,1/1,2/2,3/3,4/4,5/5,6/6,7/7,8/8,
					8/0,7/1,6/2,5/3,3/5,2/6,1/7,0/8,
					2/8,3/7,5/7,6/8} {
					% 计算第二层黑方块的左下角坐标
					\pgfmathsetmacro{\x}{\i + \I/9}
					\pgfmathsetmacro{\y}{\j + \J/9}
					% 绘制第二层黑方块（边长1/9）
					\fill[black] (\x, \y) rectangle ++(1/9, 1/9);
				}
			}
			\node[circle, fill=black, inner sep=0.1pt,
			label=left:{$p_1$}] (x) at (0,0) {};	
			\node[circle, fill=black, inner sep=0.1pt, 
			label=right:{$p_2$}] (x) at (9,0) {};
			\node[circle, fill=black, inner sep=0.1pt, label=left:{$p_4$}] (x) at (0,9) {};	
			\node[circle, fill=black, inner sep=0.1pt, label=right:{$p_3$}] (x) at (9,9) {};
			% 绘制外边框（可选）
			%\draw[thick] (0,0) rectangle (9,9);
		\end{tikzpicture}
	}
	\caption{The 21-map Vicsek cross}
	\label{fig5}
\end{figure}

The Hausdorff dimension of $K_1$ is $\alpha=\log21/\log9$, and the self-similar measure with the natural weight is the normalized $\alpha$-dimensional Hausdorff measure $\mu$ on $K_1$. By \cite[Section 7, first paragraph]{GL20B}, there exists a local regular self-similar Dirichlet form on $K_1$ with the renormalization factor $\lambda^{-1}=\frac{4}{35}$. Thus, $K_1$ has property (E) with $\sigma^*(K_1)=\frac{\log 21+\log(35/4)}{2\log 9}$.

Next, we will prove that $K_1$ satisfies the chain condition, which is used to obtain $\mathrm{HKE}_{\mathrm f}(2\sigma^*(K_1))$. 

\begin{proposition}\label{prop:6.1}
	The Euclidean metric $d$ on $K_1$ is quasiconvex and satisfies the chain condition. Consequently the heat kernel on $K_1$ satisfies $\mathrm{HKE}_{\mathrm f}(2\sigma^*(K_1))$.
\end{proposition}

\begin{proof}

Let the set of centers be
$$
A = \left\{ \left(\frac{i}{9}, \frac{i}{9}\right), \left(\frac{i}{9}, \frac{8-i}{9}\right) : 0 \leq i \leq 8 \right\} \cup \left\{ \left(\frac{2}{9}, \frac{8}{9}\right), \left(\frac{3}{9}, \frac{7}{9}\right), \left(\frac{5}{9}, \frac{7}{9}\right), \left(\frac{6}{9}, \frac{8}{9}\right) \right\},
$$
which consists of exactly $21$ points (the center $(4/9,4/9)$ is shared by both diagonals). 
The points $\{(i/9, i/9) : 0 \leq i \leq 8\}$ generate the sub-diagonals of the main diagonal from $p_1 = (0,0)$ to $p_3 = (1,1)$, while the points $\{(i/9, (8-i)/9) : 0 \leq i \leq 8\}$ generate the sub-diagonals of the anti-diagonal from $p_2 = (1,0)$ to $p_4 = (0,1)$. 

At every construction level, each diagonal is covered by its nine corresponding sub-diagonals. 
Consequently, the two full diagonals are contained in $K_1$. 
They intersect at the center of the square, thereby connecting all four boundary vertices $p_1, p_2, p_3, p_4$ by rectifiable curves. Therefore, by Theorem \ref{thm:chain-criterion}, $K_1$ is quasiconvex in the Euclidean metric $d$ and satisfies the chain condition. Thus, we know by Theorem \ref{thm:main} that the heat kernel on $K_1$ satisfies $\mathrm{HKE}_{\mathrm f}(2\sigma^*(K_1))$.
\end{proof}

\begin{remark}\label{rk:1}
 Directly verifying the chain condition for $K_1$ is technical, as it requires establishing uniform distance estimates for all levels. Thanks to Theorem \ref{thm:chain-criterion}, it suffices to verify the equivalent condition (iii), namely, that every pair of points in $V_0$ can be joined in $K_1$ by a rectifiable curve. This yields a simple proof of quasiconvexity and, consequently, the chain condition.
\end{remark}

\subsection{The 15-map Sierpi\'nski sickle}

In $\mathbb{R}^2$, let $p_1 = (0, 0)$, $p_2 = (1, 0)$, $p_3 = (\frac{1}{2}, \frac{\sqrt{3}}{2})$ be the vertices of a unit equilateral triangle of side length $1$. Divide the unit equilateral triangle into a mesh of sub-triangles of size $1/7$, and pick $15$ sub-triangles as shown in Figure \ref{fig6}. Let $\{F_i\}_{i=1}^{15}$ be the IFS on $\mathbb{R}^2$ with
\begin{equation}
	F_i(x) = \frac{1}{7}(x-a_i) + a_i,  \qquad 1\leq i \leq 15.
\end{equation}
where $a_i\in \mathbb{R}^2$.
The \emph{$15$-map Sierpi\'nski sickle} $K_2=\bigcup_{i=1}^{15} F_i(K_2)$ is a p.c.f. self-similar set with boundary $V_0=\{p_1,p_2,p_3\}$, which is also not a nested fractal.

The Hausdorff dimension of $K_2$ is $\alpha=\frac{\log 15}{\log 7}$, and the self-similar measure with the natural weight is the normalized $\alpha$-dimensional Hausdorff measure $\mu$ on $K_2$. 
By \cite[Proposition 7.1]{GL20B}, there exists some $\lambda>1$ such that
$$
R_n(p_1, p_2) \asymp R_n(p_2, p_3) \asymp R_n(p_3, p_1) \asymp \lambda^n.
$$
Hence $K_2$ has property (E) with $\sigma^*(K_2)=\frac{\log 15+\log \lambda}{2\log 7}$. 

\begin{figure}[htbp]
	\centering
	\subfloat[(1) the first level of $K_2$]{
		\begin{tikzpicture}[scale=0.6]
			\draw[fill=black] (0,0)--(1,0)--(0.5,0.866)--cycle;
			\draw[fill=black] (0+4,0)--(1+4,0)--(0.5+4,0.866)--cycle;
			\draw[fill=black] (0+5,0)--(1+5,0)--(0.5+5,0.866)--cycle;
			\draw[fill=black] (0+6,0)--(1+6,0)--(0.5+6,0.866)--cycle;
			\draw[fill=black] (0+0.5,0+0.866)--(1+0.5,0+0.866)--(0.5+0.5,0.866+0.866)--cycle;	
			\draw[fill=black] (0+3.5,0+0.866)--(1+3.5,0+0.866)--(0.5+3.5,0.866+0.866)--cycle;	
			\draw[fill=black] (0+0.5*2,0+0.866*2)--(1+0.5*2,0+0.866*2)--(0.5+0.5*2,0.866+0.866*2)--cycle;	
			\draw[fill=black] (3+0.5*2,0+0.866*2)--(4+0.5*2,0+0.866*2)--(3.5+0.5*2,0.866+0.866*2)--cycle;	
			\draw[fill=black] (0+0.5*3,0+0.866*3)--(1+0.5*3,0+0.866*3)--(0.5+0.5*3,0.866+0.866*3)--cycle;	
			\draw[fill=black] (0+0.5*3,0+0.866*3)--(1+0.5*3,0+0.866*3)--(0.5+0.5*3,0.866+0.866*3)--cycle;	
			\draw[fill=black] (3+0.5*3,0+0.866*3)--(4+0.5*3,0+0.866*3)--(3.5+0.5*3,0.866+0.866*3)--cycle;	
			\draw[fill=black] (0+0.5*4,0+0.866*4)--(1+0.5*4,0+0.866*4)--(0.5+0.5*4,0.866+0.866*4)--cycle;	
			\draw[fill=black] (2+0.5*4,0+0.866*4)--(3+0.5*4,0+0.866*4)--(2.5+0.5*4,0.866+0.866*4)--cycle;	
			\draw[fill=black] (0+0.5*5,0+0.866*5)--(1+0.5*5,0+0.866*5)--(0.5+0.5*5,0.866+0.866*5)--cycle;	
			\draw[fill=black] (1+0.5*5,0+0.866*5)--(2+0.5*5,0+0.866*5)--(1.5+0.5*5,0.866+0.866*5)--cycle;	
			\draw[fill=black] (0+0.5*6,0+0.866*6)--(1+0.5*6,0+0.866*6)--(0.5+0.5*6,0.866+0.866*6)--cycle;	
			\node[circle, fill=black, inner sep=0.1pt,
			label=left:{$p_1$}] (x) at (0,0) {};	
			\node[circle, fill=black, inner sep=0.1pt, 
			label=right:{$p_2$}] (x) at (7,0) {};
			\node[circle, fill=black, inner sep=0.1pt, label=above:{$p_3$}] (x) at (3.5,3.5*1.73) {};	
		\end{tikzpicture}
	}\hspace{40pt}
	\subfloat[(2) the second level of $K_2$]{
		\begin{tikzpicture}[scale=0.6]
			
			\def\s{0.15}
			\def\a{1}
			\def\h{0.8660254}
			
			\newcommand{\drawTenTriangles}{
				\fill[black] (0,0) -- (1*\s,0) -- (0.5*\s,0.866*\s) -- cycle;
				\fill[black] (4*\s,0) -- (5*\s,0) -- (4.5*\s,0.866*\s) -- cycle;
				\fill[black] (5*\s,0) -- (6*\s,0) -- (5.5*\s,0.866*\s) -- cycle;
				\fill[black] (6*\s,0) -- (7*\s,0) -- (6.5*\s,0.866*\s) -- cycle;
				\fill[black] (0.5*\s,0.866*\s) -- (1.5*\s,0.866*\s) -- (1*\s,1.732*\s) -- cycle;
				\fill[black] (3.5*\s,0.866*\s) -- (4.5*\s,0.866*\s) -- (4*\s,1.732*\s) -- cycle;
				\fill[black] (1*\s,1.732*\s) -- (2*\s,1.732*\s) -- (1.5*\s,2.598*\s) -- cycle;
				\fill[black] (4*\s,1.732*\s) -- (5*\s,1.732*\s) -- (4.5*\s,2.598*\s) -- cycle;
				\fill[black] (1.5*\s,2.598*\s) -- (2.5*\s,2.598*\s) -- (2*\s,3.464*\s) -- cycle;
				\fill[black] (1.5*\s,2.598*\s) -- (2.5*\s,2.598*\s) -- (2*\s,3.464*\s) -- cycle;
				\fill[black] (4.5*\s,2.598*\s) -- (5.5*\s,2.598*\s) -- (5*\s,3.464*\s) -- cycle;
				\fill[black] (2*\s,3.464*\s) -- (3*\s,3.464*\s) -- (2.5*\s,4.33*\s) -- cycle;
				\fill[black] (4*\s,3.464*\s) -- (5*\s,3.464*\s) -- (4.5*\s,4.33*\s) -- cycle;
				\fill[black] (2.5*\s,4.33*\s) -- (3.5*\s,4.33*\s) -- (3*\s,5.196*\s) -- cycle;
				\fill[black] (3.5*\s,4.33*\s) -- (4.5*\s,4.33*\s) -- (4*\s,5.196*\s) -- cycle;
				\fill[black] (3*\s,5.196*\s) -- (4*\s,5.196*\s) -- (3.5*\s,6.062*\s) -- cycle;
			}
			
			% 原始位置
			\drawTenTriangles
			
			% 向右平移3个单位
			\begin{scope}[shift={(4,0)}] \drawTenTriangles \end{scope}
			% 向右平移4个单位
			\begin{scope}[shift={(5,0)}] \drawTenTriangles \end{scope}
			\begin{scope}[shift={(6,0)}] \drawTenTriangles \end{scope}
			% 向右平移0.5,向上平移0.866（第一次）
			\begin{scope}[shift={(0.5,0.866)}] \drawTenTriangles \end{scope}
			% 向右平移0.5,向上平移0.866（第二次，重复）
			\begin{scope}[shift={(0.5+3,0.866)}] \drawTenTriangles \end{scope}
			% 向右平移2.5,向上平移0.866
			\begin{scope}[shift={(1,0.866*2)}] \drawTenTriangles \end{scope}
			\begin{scope}[shift={(4,0.866*2)}] \drawTenTriangles \end{scope}
			\begin{scope}[shift={(1.5,0.866*3)}] \drawTenTriangles \end{scope}
			\begin{scope}[shift={(4.5,0.866*3)}] \drawTenTriangles \end{scope}
			\begin{scope}[shift={(2,0.866*4)}] \drawTenTriangles \end{scope}
			\begin{scope}[shift={(4,0.866*4)}] \drawTenTriangles \end{scope}
			\begin{scope}[shift={(2.5,0.866*5)}] \drawTenTriangles \end{scope}
			\begin{scope}[shift={(3.5,0.866*5)}] \drawTenTriangles \end{scope}
			\begin{scope}[shift={(3,0.866*6)}] \drawTenTriangles \end{scope}
			\node[circle, fill=black, inner sep=0.1pt,
			label=left:{$p_1$}] (x) at (0,0) {};	
			\node[circle, fill=black, inner sep=0.1pt, 
			label=right:{$p_2$}] (x) at (7,0) {};
			\node[circle, fill=black, inner sep=0.1pt, label=above:{$p_3$}] (x) at (3.5,3.5*1.73) {};	
		\end{tikzpicture}
	}
	\caption{A Sierpi\'nski sickle}
	\label{fig6}
\end{figure}

To prove that $K_2$ does not satisfy the chain condition, we use the following proposition.

\begin{proposition}\label{prop:explicit}
For every $n\ge0$,
\begin{equation}\label{eq:explicit}
 \delta_n(p_1,p_3)=1,\qquad
 \delta_n(p_3,p_2)=\frac35+\frac{4n}{7}+\frac25\left(\frac27\right)^n,
 \qquad
\delta_n(p_1,p_2)=\frac85+\frac{4n}{7}-\frac35\left(\frac27\right)^n.
\end{equation}
In particular, $\delta_n(p_3,p_2),\delta_n(p_1,p_2)\to\infty$ as $n\to\infty$.
\end{proposition}

\begin{proof}
For every $n\ge0$, let
\begin{equation*}
  a_n=\delta_n(p_1,p_3),\qquad
 b_n=\delta_n(p_3,p_2),\qquad
 c_n=\delta_n(p_1,p_2). 
\end{equation*}
We first show the following recursive relation:
\begin{equation}\label{eq:recurrences}
 a_{n+1}=a_n,\qquad
 b_{n+1}=\frac{2a_n+5b_n+2c_n}{7},\qquad
 c_{n+1}=\frac{7a_n+3b_n+4c_n}{7}.
\end{equation}
Set $\mathcal K:=K_2$. Write $\mathcal K_i=F_i(\mathcal K)$ for $1\leq i\leq 15$. Now fix $n\ge0$. Let $G_n$ be the graph defined in \eqref{e.mg}.
Since distinct $1$-cells intersect only at boundary points, we see that any path in $G_{n+1}$ joining two global boundary
points can be decomposed according to the $1$-cells it visits.
After pruning all branches that are not used by a shortest path, the
visited cells form a finite chain
$$
\mathcal K_{w_1},\mathcal K_{w_2},\dots,\mathcal K_{w_m},
\qquad 1\leq w_j\leq 15,
$$
where consecutive cells meet at a single vertex in $V_1\setminus V_0$. Let the
corresponding vertices be
\begin{equation*}
  y_0=p,\quad y_1,\quad \dots,\quad y_m=q.
\end{equation*}
Then $y_{j-1}$ and $y_j$ both belong to the boundary of
$\mathcal K_{w_j}$. Since every path from $p$ to $q$ must pass
through these vertices in this order, its length is at least $\delta_{n+1}(p,q)$.

Since $\mathcal K$ is self-similar with contraction ratio $1/7$, the distance inside
$\mathcal K_w$ between its boundary points corresponding to
$p_i$ and $p_j$ is exactly $\delta_n(p_i,p_j)/7$, where $i,j\in \{1,2,3\}$ $(i\neq j)$. Thus each $1$-cell contributes either
$$
\frac{a_n}{7},\qquad \frac{b_n}{7},\qquad \text{or}\qquad
\frac{c_n}{7},
$$
according to which pair of boundary points it connects. We classify the
cells as follows:
\begin{itemize}
\item type $A$: the cell connects $p_1$ and $p_3$, i.e., its entry and exit points corresponding to $p_1$ and $p_3$;
\item type $B$: the cell connects $p_3$ and $p_2$;
\item type $C$: the cell connects $p_1$ and $p_2$.
\end{itemize}
To compute $a_{n+1}$, we examine the possible shortest paths from $p_1$ to $p_3$ in the first-level graph. There are two candidates:
\begin{enumerate}
    \item The path visits $7$ type $A$-cells, each contributing $a_n/7$, giving total length $a_n$.
    \item The path visits $6$ type $A$-cells, $1$ $B$-cell, and $1$ $C$-cell, with total length $\frac{6a_n + b_n + c_n}{7}$.
\end{enumerate}
By the triangle inequality on the triangle $p_1p_2p_3$, we have $b_n + c_n \ge a_n$. Therefore,
$$
\frac{6a_n + b_n + c_n}{7} \ge \frac{6a_n + a_n}{7} = a_n.
$$
Hence $a_{n+1}=a_n$. The other two rows are obtained similarly: the
shortest path from $p_3$ to $p_2$ visits $2$ type $A$-cells, $5$ type $B$-cells,
and $2$ type $C$-cells, while the shortest path from $p_1$ to $p_2$ visits $7$
type $A$-cells, $3$ type $B$-cells, and $4$ type $C$-cells. Since a shortest path can be chosen inside each cell, the above counts provide both the lower and upper bounds for $\delta_{n+1}$, yielding \eqref{eq:recurrences}.
 
Starting from $(a_0,b_0,c_0)=(1,1,1)$, \eqref{eq:recurrences} gives
 $$
 a_n=1, \qquad c_n-b_n=1-\left(\frac27\right)^n,
 \qquad 3b_n+2c_n=5+\frac{20n}{7}.
$$
Solving the above yields \eqref{eq:explicit}.
\end{proof}

\begin{proposition}\label{thm:k1-fails}
$K_2$ is not quasiconvex and does not satisfy the chain condition. Consequently, the heat kernel on $K_2$ does not satisfy $\mathrm{HKE}_{\mathrm f}(2\sigma^*(K_2))$.
%Every curve in $K_2$ joining $p_3$ to $p_2$, or $p_1$ to $p_2$, has infinite Euclidean length.  
\end{proposition}
\begin{proof}
Since $\delta_n(p_3,p_2),\delta_n(p_1,p_2)\to\infty$ as $n\to\infty$ by Proposition \ref{prop:explicit}, we know by \eqref{d_n} and Theorem \ref{thm:chain-criterion} that $K_2$ is not quasiconvex and does not satisfy the chain condition. Therefore, by \cite[Theorem 2.11]{Mur20}, the heat kernel on $K_2$ does not satisfy $\mathrm{HKE}_{\mathrm f}(2\sigma^*(K_2))$.
\end{proof}

\begin{acknowledgement}
	The authors thank Aobo Chen and Junda Zhang for helpful suggestions. The authors acknowledge the use of AI tools for language polishing and formatting. Jin Gao was supported by the National Natural Science
	Foundation of China (No. 12271282), and by the Zhejiang Provincial Natural Science
	Foundation of China (No. LQN25A010019). Zhenyu Yu was supported by the Natural
	Science Foundation of Hunan Province, China (No. 2025JJ60039) and by the National University of Defense Technology (No. ZK25-05).
\end{acknowledgement}

\end{document}